\documentclass[11pt]{article}
\usepackage{fullpage}
\usepackage{fix-cm}
\usepackage[T1]{fontenc}
\usepackage[utf8]{inputenc}
\usepackage{lmodern}
\usepackage{amsmath,amssymb,amsthm,bm,mathtools}
\usepackage{graphicx,booktabs,array,tabularx,multirow,longtable}
\usepackage{algorithm}
\usepackage[noend]{algpseudocode}
\usepackage[square]{natbib}
\usepackage{microtype}
\usepackage{enumitem}
\usepackage{placeins}
\usepackage[font=small,labelfont=bf]{caption}
\usepackage[table]{xcolor}
\usepackage[colorlinks=true,linkcolor=blue,citecolor=blue,urlcolor=blue]{hyperref}
\usepackage[nameinlink,capitalize,noabbrev]{cleveref}
\makeatletter
\providecommand{\theHALG@line}{}
\renewcommand{\theHALG@line}{\thealgorithm.\arabic{ALG@line}}
\makeatother
\newtheorem{theorem}{Theorem}[section]

\theoremstyle{definition}

\theoremstyle{remark}

\newcommand{\E}{\mathbb{E}}

\newcommand{\mask}{\mathtt{MASK}}
\newcommand{\fail}{\mathtt{FAIL}}

\newcommand{\alg}{\textsc{CGMD-IP}}
\newcommand{\ind}{\mathbf{1}}
\DeclareMathOperator{\Cat}{Cat}
\DeclareMathOperator{\clip}{clip}
\DeclareMathOperator{\median}{median}

\allowdisplaybreaks
\renewcommand{\arraystretch}{1.12}
\hypersetup{pdftitle={CGMD-IP: Masked Discrete Diffusion over Partial Assignments for Integer Programming},pdfauthor={Authors to be confirmed}}

\newcommand{\nogap}{\textnormal{--}}

\newcommand{\oursrow}{\rowcolor{black!6}}

\newcommand{\methodcite}[2]{\begin{tabular}[c]{@{}l@{}}#1\\[-2pt]{\fontsize{7.0}{8.2}\selectfont\citep{#2}}\end{tabular}}

\usepackage{tcolorbox}
\usepackage{inter}
\definecolor{abstractbg}{RGB}{241,244,247}
\makeatletter
\renewcommand{\maketitle}{}
\renewenvironment{abstract}
  {\begin{tcolorbox}[colback=abstractbg,colframe=abstractbg,boxrule=0pt,arc=3mm,
     left=4.5mm,right=4.5mm,top=4mm,bottom=4mm]
   {\sffamily\bfseries\LARGE\@title\par}\medskip
   {\sffamily\bfseries\@author\par}\bigskip\small}
  {\end{tcolorbox}}
\makeatother

\title{CGMD-IP: Masked Discrete Diffusion over\\Partial Assignments for Integer Programming}
\author{Ziyi Zhang$^\dagger$, Yorie Nakahira$^\dagger$, Guannan Qu$^\dagger$\\[2pt]{\normalfont Carnegie Mellon University}}
\date{}

\begin{document}
\maketitle
\begin{abstract}
An integer assignment can simplify constraints and restrict the remaining choices, providing information for subsequent predictions. We propose CGMD-IP, a masked discrete diffusion method for integer programming that uses these consequences throughout generation. Each intermediate state represents a partial assignment. A graph denoiser predicts unassigned values from the residual problem, while a controller applies bound propagation, objective-based dual fixing, residual-LP infeasibility checks, and bounded recovery. The base sampling chain uses no mixed-integer solver calls. We show that propagation preserves all feasible completions of the current partial assignment and that dual fixing preserves at least one optimal completion whenever one exists. On four binary benchmark families, CGMD-IP achieves the lowest mean reference gaps among the evaluated methods that generate complete assignments without mixed-integer solver calls. Across three training seeds, mean gaps to SCIP reference solutions range from 0.220\% to 7.54\%, with 100\% observed feasibility on three families and 90.4\% on capacitated facility location. The set-cover models also generate fully feasible outputs on larger instances without retraining, and CGMD-IP's samples serve as proposals for solver-assisted optimization. Code is available at \url{https://github.com/slava177/CGMD-IP}.
\end{abstract}
{\renewcommand{\thefootnote}{\fnsymbol{footnote}}\footnotetext[2]{Department of Electrical and Computer Engineering, Carnegie Mellon University, Pittsburgh, PA 15213. Emails: \texttt{\{ziyizhan, ynakahir, gqu\}@andrew.cmu.edu}.}}

\section{Introduction}\label{sec:intro}
Integer programming (IP) expresses a broad class of discrete optimization problems and has long been used to optimize supply chain logistics~\citep{balas1980set} and resource allocation~\citep{bienstock1993strong}. However, obtaining good feasible solutions remains expensive, and obtaining optimal solutions is NP-hard~\citep{wolsey2020integer,conforti2014integer}. Traditionally, integer programming solvers combine branch-and-bound, cutting planes, and primal heuristics, which typically suffer from either exponential tree growth from branching or numerical instability. Obtaining high-quality feasible solutions can still require substantial computation. Later, randomized heuristics such as Simulated Annealing~\citep{vanlaarhoven1987simulated} and Genetic Algorithm~\citep{goldberg1989genetic} improve upon existing algorithms and offer more predictable results given a fixed time window for optimization. 

With the advance of machine learning, learning-based models can amortize part of this computation by predicting decisions that guide a solver, thus reducing the optimality gap~\citep{bengio2021machine}. For example, Neural Diving fixes predicted values before completion, while Predict-and-Search constructs a region around a prediction \citep{nair2020solving,han2023gnn}. More recently, generative methods based on \emph{continuous} diffusion offer another interface: they denoise
continuous relaxations or embeddings of the integer variables and map them to integer solutions only at the end.
Guided diffusion produces relaxed solutions that can be decoded or completed~\citep{zeng2024effective}, and
constraint-aware graph diffusion corrects its intermediate continuous predictions~\citep{divito2026learning}. 

While current continuous diffusion-based methods perform remarkably well, they mostly denoise continuous variables, and continuous diffusion misses the information carried by integer values in integer programming. Specifically, an intermediate integer decision changes the optimization problem
that remains to be solved. For example, selecting a set can satisfy
several set-cover constraints, while selecting an independent-set
vertex forces its neighbors to zero. These consequences provide
information for subsequent predictions that diffusion-based solvers should utilize, yet this information is difficult to integrate into continuous diffusion. 

This naturally motivates using masked discrete diffusion to solve integer programming. Masked diffusion learns to reconstruct discrete values
that have been replaced by a special mask symbol, denoted by $\mask$. The generation process starts from a fully masked vector and progressively fills in integer values.
Each intermediate state therefore represents a partial assignment,
with explicitly assigned and unassigned variables. 
This representation
provides a natural interface for using the residual constraints
induced by earlier decisions to guide subsequent generation.
Solution expansion has recently been combined with diffusion models for combinatorial optimization: COExpander expands
partial solutions between global predictions conditioned on them \citep{ma2025coexpander}, and NExCO makes this
expansion the reverse process of a masked diffusion model, admitting the most confident values while a feasibility rule
holds \citep{wang2026nexco}. However, both are designed for specific graph problems, such as maximum independent set,
and keep their partial solutions feasible with rules written for each problem. Extending them to general integer
programs, such as coverage-aware completion for weighted set cover or coordinated opening, assignment, and capacity
handling for facility location, requires non-trivial adaptation, particularly of the representation and the decoding.
It is therefore natural to ask:
\emph{Can we develop a masked diffusion method for integer programming
that incorporates constraint reasoning throughout generation?}

\textbf{Contribution.} In this paper, we answer the above question affirmatively and propose CGMD-IP, a masked
diffusion method for integer programming that uses the consequences of partial assignments to guide generation.
Specifically, CGMD-IP uses a graph neural network (GNN) as its denoiser, predicts a distribution over each masked variable's values, and reveals the values it is most confident in. The key innovations are
(1)~\emph{propagation and dual fixing inside the reverse chain}: after every sampled value, bound propagation fixes the
values that the constraints force, and dual fixing sets a variable to its cheaper value once every constraint that this
move could violate already holds for all remaining choices, so every prediction is made on the propagated state; and
(2)~\emph{certified rollback and recovery}: a block of decisions is rolled back only when a verified residual-LP
infeasibility certificate shows that it has no feasible completion, and a stalled chain remasks the decisions implicated
in the last contradiction together with its least confident decisions, so that, unlike standard masked diffusion, in
which an unmasked value is final, the chain can revise earlier decisions.
We prove that propagation never removes a feasible completion of the current partial assignment and that dual fixing
always keeps at least one of its optimal completions whenever one exists, so neither step worsens the best objective
reachable from the current partial assignment. With training seeds $\{0,1,2\}$ and inference seed $0$, \alg\  achieves the lowest mean reference gaps among the evaluated methods that generate complete assignments without mixed-integer solver calls. Compared with greedy, it reduces mean reference gaps by approximately 53.2\%, 88.9\%, and 82.7\% on set cover, combinatorial auctions, and
independent set, respectively.

\section{Related Work}\label{sec:related}
\paragraph{Learning primal solutions.}
Variable--constraint graph representations support learned branching and primal prediction \citep{gasse2019exact,bengio2021machine,prouvost2020ecole}. Neural Diving fixes predicted values before solver completion \citep{nair2020solving}. Predict-and-Search constructs a trust region around a prediction, and ConPaS improves the predictor through contrastive training \citep{han2023gnn,huang2024contrastive}. Our base chain makes integer decisions throughout generation, while the separately evaluated CompleteSol (CS) and trust-region variants combine its predictions with mixed-integer optimization.

\paragraph{Diffusion and constrained generation.}
IP-guided diffusion generates continuous solution embeddings before decoding~\citep{zeng2024effective}, and joint continuous--integer flow provides another continuous-space approach \citep{li2026fmip}. Constraint-aware graph diffusion applies relaxation or mixed-integer corrections during denoising~\citep{divito2026learning}. Absorbing-state and masked diffusion learn clean-value conditionals on partially observed discrete states \citep{austin2021structured,sahoo2024simple,shi2024simplified}, and confidence-based revelation is also used by MaskGIT \citep{chang2022maskgit}. Constrained discrete diffusion and SearchDiff study constraint handling and search during generation \citep{cardei2025constrained,ta2026searchdiff}. Generative large-neighborhood search uses discrete denoising trajectories to select set-cover neighborhoods \citep{jaziri2026generative}. Our work is also related to combinatorial optimization. Most notably, COExpander combines global prediction conditioned on partial solutions with adaptive determination of additional variables through problem-specific assignment rules~\citep{ma2025coexpander}. NExCO realizes solution expansion within masked diffusion, using a time-agnostic graph denoiser and confidence-guided feasibility projection~\citep{wang2026nexco}. While both COExpander and NExCO
already exploit intermediate discrete decisions during solution construction, expanding them to general integer programming problems, such as coverage-aware completion for weighted set cover and coordinated opening, assignment, and capacity handling for facility location, requires non-trivial adaptation, particularly on representation and decoding choices. In contrast, CGMD-IP is specifically designed for integer programming problems. 

\paragraph{Constraint reasoning within generation.}
Propagation, dual reductions, and conflict reasoning are established techniques in mathematical programming ~\citep{savelsbergh1994preprocessing,achterberg2020presolve,achterberg2007conflict}. CGMD-IP adopts existing masked conditionals and constraint-processing operations and couples them through the residual IP state, with bound propagation, objective-based dual fixing, certified LP rejection, and decision-level rollback. In other generative IP methods, constraints enter through guidance, through relaxation or mixed-integer corrections of
continuous intermediate predictions, or through a solver completion of the final sample
\citep{zeng2024effective,divito2026learning}, and constrained discrete diffusion projects its samples onto the
constraints \citep{cardei2025constrained}. CGMD-IP instead applies sound inference to every discrete partial state as it
is generated: a value refuted by propagation is never sampled, and every forward pass of the network sees the state
after propagation and dual fixing.

\section{Preliminaries}\label{sec:preliminaries}
\subsection{Integer programming}\label{sec:problem}
We consider a finite-domain integer program $I=(A,b,c,\bowtie,D)$,
\begin{equation}\label{eq:ip}
 \min_{x\in D}F_I(x):=c^\top x
 \quad\text{subject to}\quad a_j^\top x\ \bowtie_j\ b_j,\qquad j=1,\ldots,m.
\end{equation}
Here $A\in\mathbb R^{m\times n}$ has rows $a_j^\top$, $b\in\mathbb R^m$, $c\in\mathbb R^n$, $\bowtie_j\in\{\le,\ge,=\}$, and $D=\prod_i D_i$, where each $D_i$ is a finite integer interval. The endpoints $\min D_i$ and $\max D_i$ are the \emph{bounds} of variable $i$, and $D_i=\{0,1\}$ for a binary
variable. The \emph{feasible set} of $I$ is
\[
  \mathcal F_I=\{x\in D:\ a_j^\top x\bowtie_j b_j,\ j=1,\dots,m\}.
\]
We seek a sampler whose outputs are verified feasible, $x\in\mathcal F_I$, with a low objective $F_I(x)$.

\textbf{Example: Weighted Set Cover.} Here we introduce weighted set cover, which seeks a minimum-cost collection of sets that covers every element. Let $x_i\in\{0,1\}$ indicate whether set $i$ is selected, and let $a_{ji}=1$ if set $i$ contains element $j$
and $a_{ji}=0$ otherwise. The problem is
\[
    \min_{x\in\{0,1\}^n} c^\top x
    \qquad\text{subject to}\qquad Ax\ge \mathbf{1},
\]
where $c_i>0$ is the cost of selecting set $i$.
Selecting a set satisfies the coverage requirements for its elements,
while excluding a set removes it from the remaining choices.
If an uncovered element has only one available covering set, that set
must be selected. Thus, intermediate integer decisions change the
residual problem that subsequent decisions must address.

\subsection{Graph neural networks for integer programming}
\label{sec:gnn}
A graph neural network (GNN) computes node representations by repeatedly passing and aggregating information along graph edges. An integer program admits a bipartite variable--constraint graph,
with one node per variable, one node per constraint, and an edge between variable $i$ and constraint $j$ whenever $a_{ji}\ne 0$~\citep{gasse2019exact}. Node features describe variable and constraint attributes, while
edge features encode the corresponding coefficients.

Message passing alternates between updating constraint
representations from their incident variables and updating variable representations from their incident constraints.
This allows variables coupled through shared constraints to
influence one another's representations.
In our method, this network is the denoiser of masked diffusion: a prediction head
maps each variable's final representation to a distribution over that variable's values.

\subsection{Masked diffusion}\label{sec:masking}

Masked diffusion generates a discrete vector by starting from a vector in which every
coordinate is a special symbol \texttt{MASK} and filling in the masked coordinates over $K$ steps. For an IP instance,
a masked state is a partial assignment $Z\in\prod_i(D_i\cup\{\texttt{MASK}\})$. The visible and masked coordinates are
$V(Z)=\{i: Z_i\neq\texttt{MASK}\}$ and $M(Z)=[n]\setminus V(Z)$, respectively. The feasible completions of $Z$ are
\begin{equation}
    \mathcal{F}_I(Z)
    =
    \{x\in\mathcal{F}_I:
      x_i=Z_i \text{ for every } i\in V(Z)\}.
\end{equation}

\paragraph{Forward process.} Training uses a \emph{solution pool} for every training instance: a set $\mathcal S_I\subseteq\mathcal F_I$ of up to 50
distinct feasible solutions of $I$ that SCIP finds within 1{,}000\,s, each re-verified against the constraints. An instance often has a unique optimal solution, but a solver also finds good feasible
solutions on the way, and the pool keeps them. Let $\hat\pi_I$ be a weighted empirical distribution over
$\mathcal S_I$ that favors low-objective members. The forward process corrupts a clean
solution $x^0\sim\hat\pi_I$ by masking each coordinate independently with probability $1-\alpha_k$, where
$\alpha_k=1-k/K$ and $K=64$:
\begin{equation}\label{eq:mask}
 q_k(Z_i\mid x_i^0)=\alpha_k\ind\{Z_i=x_i^0\}+(1-\alpha_k)\ind\{Z_i=\mask\}.
\end{equation}
Level $k=0$ is the clean solution and level $K$ is the fully masked vector.

\paragraph{Denoiser.} The only learned component of masked diffusion is the \emph{denoiser}, a neural network with parameters $\theta$ that
takes one partially masked solution $Z$ and the instance $I$ and outputs, for every masked coordinate $i\in M(Z)$, a
categorical distribution $p_{\theta,i}(\cdot\mid Z,I)$ over the domain $D_i$. The network parameterizes the clean-value
posterior of the forward process,
\begin{equation}
  p_{\theta,i}(v\mid Z,I)\approx\Pr\big(X^0_i=v\mid Z^k=Z,\,I\big),\qquad v\in D_i,
\end{equation}
and is trained by masking pool solutions with \eqref{eq:mask} and minimizing the cross-entropy of the clean values at
the masked coordinates. Visible coordinates are never changed. Because the
masks are drawn independently of the values, this posterior depends on $Z$ only through its visible values and not on
the level $k$~\citep{sahoo2024simple,shi2024simplified}. For completeness, we offer a short proof in \Cref{thm:app-posterior}. 

\paragraph{Reverse process.} Generation starts from the fully masked vector and runs the levels from $k=K$ down to
$k=1$. At level $k$, one denoising step evaluates the denoiser once on the current $Z$ and unmasks each masked
coordinate independently with probability $(\alpha_{k-1}-\alpha_k)/(1-\alpha_k)=1/k$, drawing its value from
$p_{\theta,i}(\cdot\mid Z,I)$. For each step, visible coordinates are unchanged, and at $k=1$ every remaining coordinate is unmasked. A
denoising step thus takes one partially masked solution and unmasks some of its coordinates.

\paragraph{What this leaves out for integer programming.} Every intermediate state $Z$ is a partial assignment, and the
problem left for its masked coordinates is again an integer program, the \emph{residual problem}. Standard masked
diffusion uses none of this structure: a generic denoiser must infer the residual problem from the instance and the
token vector, values are drawn without checking any constraint, and an unmasked value is final, even when it leaves
$\mathcal F_I(Z)$ empty. Section~\ref{sec:alg_dev} builds the residual problem into the denoiser's input and adds a
controller that checks the constraints after every drawn value and can undo decisions.

\section{Method}\label{sec:alg_dev}\label{sec:Algorithm}
\begin{figure}[tbp]
 \centering
 \includegraphics[width=\textwidth]{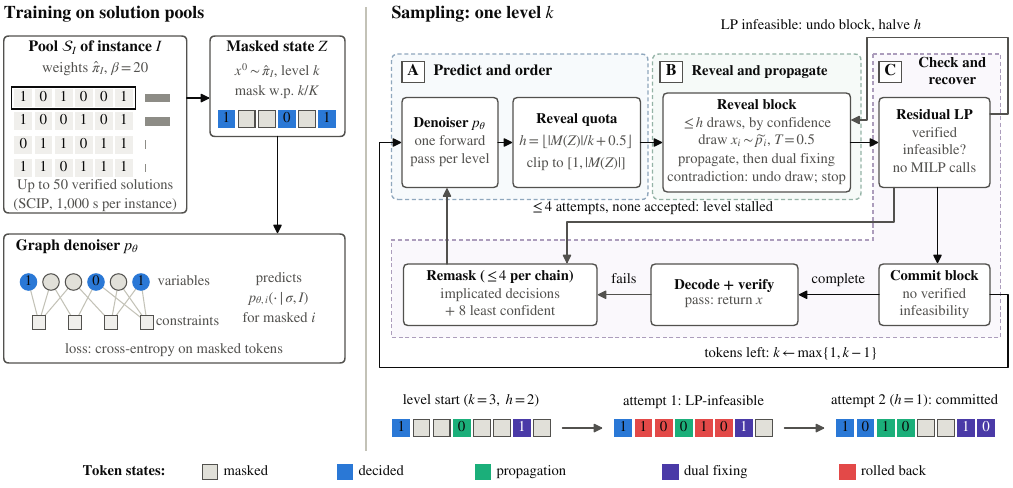}
 \caption{Training and sampling in CGMD-IP. Training (left) masks a verified pool solution and learns to predict its missing values. One sampling level (right) has three parts. \textbf{Predict and order:} predict from the controller state and order masked variables by confidence. \textbf{Reveal and propagate:} draw values sequentially, applying propagation and dual fixing after each draw. \textbf{Check and recover:} check the residual
 LP and commit or retry the block. A stalled level or failed final verification
 triggers selective remasking and a new prediction. Only complete assignments
 accepted by the original-instance verifier are returned. The lower token strips
 are a schematic example of a rejected block and a committed retry.}
 \label{fig:overview}
\end{figure}

CGMD-IP combines the masked denoiser of \Cref{sec:masking} with a controller that maintains the residual problem and checks proposed values. Each \emph{generation level} evaluates the denoiser once and attempts to add a
\emph{block} of sampled decisions and their implied fixings. We group this process into three parts: \textbf{A} predict and order,
\textbf{B} reveal and propagate, and \textbf{C} check and recover, as shown in \Cref{fig:overview}.

\subsection{Predict and order}\label{sec:predict_and_order}
\paragraph{Controller state.}
The token vector $Z$ records the partial assignment. To track its consequences,
the controller maintains a state $\sigma$ consisting of $Z$, decision indicators,
working bounds, and admissible domains. The indicator $\delta_i=1$ marks a value
sampled from the denoiser, while $\delta_i=0$ marks a derived value or a masked variable.
The bounds $\ell\le u$ include all current fixings and bound tightenings and
define the working box $B_\sigma=[\ell,u]$. A visible variable has
$\ell_i=u_i=Z_i$, and $D_i(\sigma)\subseteq D_i\cap[\ell_i,u_i]$ contains its
admissible values. A singleton domain is fixed immediately, so every masked
binary variable still admits both values. For each row $j$, the smallest and
largest activities over the working box are
\begin{equation}\label{eq:activity}
 L_j=\sum_i\min\{a_{ji}\ell_i,a_{ji}u_i\},\qquad
 U_j=\sum_i\max\{a_{ji}\ell_i,a_{ji}u_i\}.
\end{equation}

\paragraph{Denoiser input features.}
The denoiser uses the fixed bipartite variable--constraint graph of \Cref{sec:gnn}.
Static features describe costs, original bounds, row senses, right-hand sides,
coefficients, and root-LP information. Dynamic features are recomputed from
$\sigma$ before each prediction. Variable nodes record mask status, visible
values, admissible-domain fractions, and $\delta_i$. Row nodes record fixed
contributions, residual slacks $b_j-L_j$ and $U_j-b_j$, the fraction of fixed
variables, and whether the row holds throughout $B_\sigma$.
The prediction $p_{\theta,i}(\cdot\mid\sigma,I)$ therefore uses both earlier
decisions and their consequences for the remaining variables.
Appendix~\ref{app:implementation} gives the feature definitions, network
architecture, training objective, and optimization settings.

\paragraph{Confidence order and quota.}
The denoiser is evaluated once at the start of a level. Masked variables are
ordered by the untempered confidence $\max_v p_{\theta,i}(v\mid\sigma,I)$,
with random tie-breaking, as in confidence-ordered masked generation
\citep{chang2022maskgit}. The decision quota is
\begin{equation}\label{eq:block-count}
 h=\clip\!\left(\left\lfloor |M(Z)|/k+\tfrac12\right\rfloor,1,|M(Z)|\right).
\end{equation}
The order and the quota will be used in the ``reveal'' stage (\Cref{sec:feedback}).
The controller saves the current state as $\sigma_{\mathrm A}$ before the ``reveal and propagate'' step. All attempts at this level reuse the same predictions and confidence order.

\subsection{Reveal and propagate}\label{sec:feedback}

Following the order from \Cref{sec:predict_and_order}, the controller proposes up to $h$
sampled decisions on variables that remain masked. Each value is drawn from
the variable's current admissible domain at temperature $T=0.5$:
\begin{equation}\label{eq:temperature}
 \widetilde p_i(v)=
 \frac{p_{\theta,i}(v\mid\sigma_{\mathrm A},I)^{1/T}}
 {\sum_{w\in D_i(\sigma)}p_{\theta,i}(w\mid\sigma_{\mathrm A},I)^{1/T}},
 \qquad v\in D_i(\sigma),\qquad x_i\sim\Cat(\widetilde p_i).
\end{equation}
The prediction at $\sigma_{\mathrm A}$ stays fixed within the level, while the
current domains $D_i(\sigma)$ change after each draw. After every sampled value,
the controller alternates the following two operations until neither changes
the state.

\paragraph{Propagation.}
Propagation tightens bounds using the constraints
\citep{savelsbergh1994preprocessing}. For a row written as $a_j^\top x\le b_j$,
$L_j>b_j$ means that even its smallest possible activity violates the row.
Otherwise, the row can exclude values incompatible with the current bounds of
the other variables. In set cover, an uncovered element with only one available
covering set forces that set to one. If no covering set remains, the partial
assignment cannot be completed. These deductions preserve every feasible
completion of the current state. Appendix~\ref{app:proofs} gives the
bound-tightening formulas and their justification.

\paragraph{Dual fixing.}
Dual fixing uses the objective to remove unnecessary choices
\citep{achterberg2020presolve}. For $c_i\ne0$, the cheaper endpoint is $\ell_i$
when $c_i>0$ and $u_i$ when $c_i<0$. The controller fixes $x_i$ to this endpoint
when every constraint that the move could violate already holds throughout the
working box. Any feasible completion can then be changed to use this endpoint
without violating a constraint or increasing its cost, so the best objective
attainable from the current state is preserved
(Theorem~\ref{thm:app-constraint-processing}). In set cover, an undecided set can
be fixed to zero once every element it contains is already covered by other
fixed selected sets.

Only sampled decisions count toward $h$, and variables fixed by propagation or dual
fixing are skipped. The controller records the reasons for bound changes. If
propagation finds a contradiction, it undoes the latest draw and its derived
fixings and stops adding decisions to the block.

\subsection{Check and recover}\label{sec:reverse}

\paragraph{Residual-LP check and retries.}
Propagation checks individual rows and can miss contradictions involving several
rows together. After a nonempty block, the controller solves the residual LP,
which relaxes the remaining variables to real values under the current fixings
and bounds and checks all rows jointly. Every integer completion also satisfies
this relaxation, so verified LP infeasibility rules out an integer completion.
In that case, the controller restores the state saved in Part~\textbf{A}, halves
$h$ ($h\gets\lfloor h/2\rfloor$), and retries Part~\textbf{B} with fresh draws
and the same cached predictions. An empty block is retried in the same way.
Retries stop after four attempts or when the halved quota is zero.

\paragraph{Commitment and verification.}
A nonempty block that is not verified infeasible is committed, and
$k\gets\max\{1,k-1\}$. If masked variables remain, generation returns to Part~\textbf{A} with updated
features. The LP solution does not assign variable values, and a feasible
relaxation does not establish integer feasibility. A complete assignment is
therefore returned only after verification against the original instance.

\paragraph{Recovery.}
If no block can be committed, or a complete assignment fails verification,
the controller remasks the decisions implicated in the last contradiction,
tracing the recorded reasons as in conflict analysis~\citep{achterberg2007conflict}.
If no implicated decisions are available, it uses the last block instead. It
also remasks the eight least-confident decisions, then rebuilds the state by
replaying the retained decisions through propagation and dual fixing. The level
index is reset to match the rebuilt mask fraction, and generation returns to
Part~\textbf{A}. A chain permits at most four recoveries. It returns $\fail$ if
another recovery is needed after these four, or if rebuilding exposes
contradictory retained decisions.

\begin{algorithm}[tbp]
\caption{CGMD-IP: masked generation with constraint feedback}\label{alg:sampler}
\begin{algorithmic}[1]
\Require Instance $I$, denoiser $p_\theta$, $K=64$, temperature $T=0.5$
\State Compute root-LP features and initialize masked state, bounds, and empty decision log
\State Propagate and dual-fix, and return $\fail$ if contradictory
\State Set $k\gets K$ and the recovery count $\rho\gets0$
\While{true}
 \If{all variables are visible and the original-instance verifier accepts $x=Z$}
  \State \Return $x$
 \EndIf
 \If{some variables remain masked}
  \State Predict $p_\theta$ and quota $h$, and save the state and decision-log snapshot
  \For{$a=1,\ldots,4$ while $h\ge1$}
   \State Restore the snapshot and propose up to $h$ decisions with propagation and dual fixing
   \If{the block is nonempty and its residual LP is not certified infeasible}
    \State Commit it, set $k\gets\max\{1,k-1\}$, and \textbf{continue the while-loop}
   \EndIf
   \State Restore the snapshot and set $h\gets\lfloor h/2\rfloor$
  \EndFor
 \EndIf
 \If{$\rho=4$} \State \Return $\fail$ \EndIf
 \State Remask implicated/last-block and eight least-confident decisions, and rebuild all implications
 \If{retained decisions are contradictory} \State \Return $\fail$ \EndIf
 \State $\rho\gets \rho+1$, reset $k$ to match the rebuilt mask fraction
\EndWhile
\end{algorithmic}
\end{algorithm}

\paragraph{Solver-assisted variants.} We also introduce solver-assisted variants for our approach. For \textit{CGMD-IP + CompleteSol}, \emph{CompleteSol (CS)} retains 20\% of proposed values and invokes SCIP completion with a nominal 1\,s cap~\citep{zeng2024effective}, which does not need to preserve an already feasible proposal. In a separate 1,000\,s study, \emph{CGMD-IP + TR} uses at most half the budget to find a verified sample, then gives SCIP a Predict-and-Search-style trust region (TR) and the remaining time. \Cref{app:timed} specifies their budgets and failure handling.

\section{Experiments}\label{sec:simulation}
\subsection{Experimental setup}\label{sec:setup}
We evaluate our methods on four IP datasets generated by the
Ecole library~\citep{prouvost2020ecole} as in the benchmark papers~\citet{gasse2019exact,zeng2024effective}:
\begin{enumerate}
    \item Set cover (SC) is to find a least-cost collection of subsets that covers a given universal set.
    \item Capacitated facility location (CF) is to locate a number of facilities to serve sites with given demand, aiming to minimize total cost.
    \item Combinatorial auctions (CA) is to select bids on bundles of goods, no two sharing a good, to maximize the revenue
    \item Independent set (IS)  is to find the maximum subset of nodes in an undirected graph such that no pair of nodes is connected.

\end{enumerate}
Each family has 800 training, 100 validation, and 100 test instances. The training sizes are 2,000 SC variables, 100 customers and 50 facilities for CF, 500 items and 1,500 bids for CA, and 1,500 IS vertices. We additionally test SC at 3,000 and 4,000 variables, without retraining. Appendix~\ref{app:benchmarks} gives formulations and generator settings.

\paragraph{Baselines and implementation.}
We compare with greedy heuristics, SCIP and Gurobi, IP Guided DDPM and IP Guided DDIM~\citep{zeng2024effective}, Constrained Graph Diffusion (CGD) ~\citep{divito2026learning}, Predict-and-Search~\citep{han2023gnn}, ConPaS~\citep{huang2024contrastive}, and Apollo-MILP~\citep{liu2025apollo}. All trained models use the same instance splits and verified solution pools, with each method's own training protocol over the 800 training instances. Predict-and-Search, ConPaS, and Apollo-MILP hold out 160 of them to select their checkpoints, as in the released code of Predict-and-Search. We use three training seeds $\{0,1,2\}$ and inference seed $0$.

\paragraph{Metrics and table conventions.}
Complete-sample evaluation draws 30 outputs per test instance. We report the feasible-output percentage and the signed reference gap. For seed $s$, let $x_{sij}$ be the $j$-th output on test instance $I_i$, let $\mathcal A_s$ contain the pairs $(i,j)$ with $x_{sij}$ feasible, and let $r_i$ be the reference objective of $I_i$. In minimization form, the gap is computed as 
\begin{equation}\label{eq:aggregate-gap}
 \bar o_s=\frac{1}{|\mathcal A_s|}\sum_{(i,j)\in\mathcal A_s}F_{I_i}(x_{sij}),\quad
 \bar r_s=\frac{1}{|\mathcal A_s|}\sum_{(i,j)\in\mathcal A_s}r_i,\quad
 \mathrm{Gap}_s=\frac{\bar o_s-\bar r_s}{\max\{|\bar o_s|,|\bar r_s|\}}.
\end{equation}
The main tables report gaps as mean $\pm$ sample standard deviation over three training seeds, with objective and feasibility means. The reference objective is the best objective value found by running single-thread SCIP on each instance for 3,600\,s. For comparison, we also report Gurobi with a 100\,s limit, which performs better in one of the four benchmark families, resulting in a negative reference gap.

\subsection{Main benchmark comparison}\label{sec:complete-results}
We present the experimental results in this section. To examine the stability of the methods, we train three models with seeds $\{0,1,2\}$ and test on seed $0$ and produce three outputs. When some models produce no feasible output, Obj. and Gap use the remaining seeds: a gap from one seed is shown without a standard deviation, and a gap from two seeds is shown as the mean $\pm$ standard deviation. Table~\ref{tab:complete} groups methods by solver use. Group A produces complete assignments without mixed-integer linear programming (MILP) solver calls. Group B performs final completion or repair, with a nominal 1\,s SCIP cap for the local completion rows.

\begin{table}[!tbp]
\centering
\caption{Overall comparison on the four training-size benchmark families. Obj., Gap (\%), and Fea. (\%) denote objective, signed reference gap, and feasibility. -- denotes no feasible output.}
\label{tab:complete}
\begingroup
\fontsize{8.2}{9.7}\selectfont
\setlength{\tabcolsep}{1.4pt}
\renewcommand{\arraystretch}{1.08}
\renewcommand{\methodcite}[2]{\parbox[c]{\linewidth}{\raggedright #1\par\vspace{-1pt}\fontsize{7.0}{7.8}\selectfont\citep{#2}}}
\resizebox{\textwidth}{!}{%
\begin{tabular}{@{}>{\raggedright\arraybackslash}m{80pt}rrrrrrrrrrrr@{}}
\toprule
\textbf{Method} & \multicolumn{3}{c}{\textbf{SC(2000)} (min)} & \multicolumn{3}{c}{\textbf{CF} (min)} & \multicolumn{3}{c}{\textbf{CA} (max)} & \multicolumn{3}{c}{\textbf{IS} (max)} \\
\cmidrule(lr){2-4} \cmidrule(lr){5-7} \cmidrule(lr){8-10} \cmidrule(lr){11-13}
 & Obj. $\downarrow$ & Gap $\downarrow$ & Fea. $\uparrow$ & Obj. $\downarrow$ & Gap $\downarrow$ & Fea. $\uparrow$ & Obj. $\uparrow$ & Gap $\downarrow$ & Fea. $\uparrow$ & Obj. $\uparrow$ & Gap $\downarrow$ & Fea. $\uparrow$ \\
\midrule
\multicolumn{13}{@{}l}{\textit{Reference solutions and solver heuristics}} \\[1pt]
\methodcite{Gurobi (100 s)}{gurobi2026} & 169.0 & 0.101 & 100 & 11,411.4 & $-0.021$ & 100 & 36,029.6 & 1.137 & 100 & 686.1 & 0.000 & 100 \\
\methodcite{SCIP (3,600 s)}{achterberg2009scip} & 168.8 & 0.00 & 100 & 11,413.8 & 0.00 & 100 & 36,443.9 & 0.00 & 100 & 686.1 & 0.000 & 100 \\
\methodcite{SCIP}{achterberg2009scip} & 2,020.6 & 91.65 & 100 & 85,277.9 & 86.62 & 100 & 30,113.8 & 17.37 & 100 & 450.7 & 34.318 & 100 \\
\methodcite{Gurobi}{gurobi2026} & 1,909.3 & 91.16 & 100 & 54,924.2 & 79.22 & 100 & 26,594.0 & 27.03 & 100 & 420.9 & 38.661 & 100 \\
\midrule
\multicolumn{13}{@{}l}{\textit{A. Complete assignments without MILP calls}} \\[1pt]
Greedy & 182.2 & 7.38 & 100 & 13,431.8 & 15.02 & 100 & 30,890.9 & 15.24 & 100 & 677.4 & 1.272 & 100 \\
\methodcite{Neural Diving}{nair2020solving} & 176.9 & $11.66\,\pm\,0.98$ & 0.13 & \nogap & \nogap & 0.0 & \nogap & \nogap & 0.0 & \nogap & \nogap & 0.0 \\
\methodcite{IP Guided DDPM}{zeng2024effective} & 749.6 & $63.74\,\pm\,33.09$ & 49.5 & \nogap & \nogap & 0.0 & 0.0 & 100.00 & 33.3 & 2.6 & 99.624 & 31.6 \\
\methodcite{IP Guided DDIM}{zeng2024effective} & 633.2 & $58.82\,\pm\,29.11$ & 97.7 & \nogap & \nogap & 0.0 & 22,623.5 & $37.93\,\pm\,9.61$ & 86.3 & 499.4 & $27.205\,\pm\,5.423$ & 96.5 \\
\methodcite{CGD (relaxation)}{divito2026learning} & 191.1 & $28.81\,\pm\,2.68$ & 0.32 & \nogap & \nogap & 0.0 & 4,573.3 & $87.45\,\pm\,0.70$ & 100 & 578.8 & $15.637\,\pm\,0.916$ & 100 \\
\oursrow \textbf{CGMD-IP} & 174.8 & $\boldsymbol{3.45\,\pm\,0.65}$ & 100 & 12,343.4 & $\boldsymbol{7.54\,\pm\,2.16}$ & 90.4 & 35,828.4 & $\boldsymbol{1.69\,\pm\,0.33}$ & 100 & 684.6 & $\boldsymbol{0.220\,\pm\,0.063}$ & 100 \\
\midrule
\multicolumn{13}{@{}l}{\textit{B. Final completion or repair}} \\[1pt]
\methodcite{SCIP (1 s)}{achterberg2009scip} & 177.6 & 4.97 & 100 & 14,533.3 & 21.46 & 100 & 30,137.4 & 17.30 & 100 & 662.7 & 3.413 & 100 \\
\methodcite{Neural Diving + CompleteSol}{nair2020solving} & 180.3 & $6.37\,\pm\,0.17$ & 100 & 14,342.3 & $20.42\,\pm\,0.12$ & 100 & 30,199.9 & $17.13\,\pm\,0.00$ & 100 & 663.3 & $3.322\,\pm\,0.014$ & 100 \\
\methodcite{Predict-and-Search}{han2023gnn} & 175.3 & $3.72\,\pm\,0.01$ & 100 & 14,495.4 & $21.26\,\pm\,0.00$ & 100 & 30,514.4 & $16.27\,\pm\,0.00$ & 100 & 662.7 & $3.413\,\pm\,0.000$ & 100 \\
\methodcite{ConPaS}{huang2024contrastive} & 175.2 & $3.65\,\pm\,0.02$ & 100 & 14,474.9 & $21.15\,\pm\,0.00$ & 100 & 30,500.5 & $16.31\,\pm\,0.07$ & 100 & 662.7 & $3.413\,\pm\,0.000$ & 100 \\
\methodcite{Apollo-MILP}{liu2025apollo} & 180.9 & $6.68\,\pm\,0.89$ & 100 & 14,484.3 & $21.20\,\pm\,0.26$ & 100 & 31,704.3 & $13.01\,\pm\,0.11$ & 100 & 680.4 & $0.831\,\pm\,0.533$ & 100 \\
\methodcite{IP Guided DDIM + CompleteSol}{zeng2024effective} & 227.0 & $22.94\,\pm\,17.21$ & 100 & 14,860.8 & $23.18\,\pm\,1.50$ & 100 & 32,054.7 & $12.04\,\pm\,0.29$ & 100 & 663.2 & $3.335\,\pm\,0.064$ & 100 \\
\methodcite{CGD (final repair)}{divito2026learning} & 391.6 & $56.80\,\pm\,2.52$ & 100 & 13,986.9 & $18.38\,\pm\,1.54$ & 100 & 10,054.2 & $72.41\,\pm\,2.06$ & 100 & 609.1 & $11.221\,\pm\,1.841$ & 100 \\
\oursrow \textbf{CGMD-IP + CompleteSol} & 174.4 & $\boldsymbol{3.22\,\pm\,0.14}$ & 100 & 12,321.6 & $\boldsymbol{7.36\,\pm\,1.00}$ & 100 & 35,419.9 & $\boldsymbol{2.81\,\pm\,0.35}$ & 100 & 685.7 & $\boldsymbol{0.057\,\pm\,0.011}$ & 100 \\
\bottomrule
\end{tabular}
}
\endgroup
\end{table}

CGMD-IP has the lowest gap in group A on all four training-size families: $3.45\%$ on SC, $7.54\%$ on CF, $1.69\%$ on CA, and $0.220\%$ on IS. Every sample is feasible on SC, CA, and IS. CF has $90.4\%$ feasibility, so its conditional quality must be read together with this lower output rate.

CGMD-IP also has lower reported gaps than the published IP Guided DDPM and IP Guided DDIM results on all six standard sets \citep{zeng2024effective} (\Cref{tab:published-complete} and \Cref{tab:published-transfer}). This descriptive comparison retains their original draws and Gurobi 100\,s references, alongside our independent draws and references.

For group B, with 1\,s completion, CGMD-IP becomes fully feasible and has the lowest gap on all four families: on CF it gives $7.36\%$ against $18.38\%$ for CGD final repair. Completion improves SC, CF, and IS quality but worsens the already feasible CA proposals ($2.81\%$ versus $1.69\%$) because CompleteSol need not preserve the original solution. On CF, CompleteSol retains 20\% of the proposal, as on the other families. \citet{zeng2024effective} state 10\% for CF, and at 10\% our CF completion gives $10.92\pm0.42\%$, still the lowest in group B (\Cref{tab:cf-coverage} in Appendix~\ref{app:baselines}). These results motivate reading sample generation and solver-assisted optimization as distinct uses of the method.

\subsection{Generalization to larger instances}\label{sec:transfer-results}
Table~\ref{tab:transfer} evaluates the SC(2000) models at 3,000 and 4,000 variables. CGMD-IP remains fully feasible, with mean gaps of $5.23\%$ and $6.53\%$. Greedy achieves $7.07\%$ and $7.19\%$, respectively: CGMD-IP is better at 3,000 variables on all seeds, and has the lower mean at 4,000. CGMD-IP + CS has the lowest mean gaps in the larger-size completion group.

\begin{table}[!tbp]
\centering
\caption{Set-cover transfer without retraining. The SC(2000) models are evaluated at 3,000 and 4,000 variables. None of these instances was used to set the sampler. Obj. is the mean objective. Gap and Fea. are percentages.}
\label{tab:transfer}
\begingroup
\fontsize{8.8}{10.3}\selectfont
\setlength{\tabcolsep}{2.1pt}
\renewcommand{\arraystretch}{1.08}
\begin{tabular}{@{}lrrrrrr@{}}
\toprule
\textbf{Method} & \multicolumn{3}{c}{\textbf{SC(3000)} (min)} & \multicolumn{3}{c}{\textbf{SC(4000)} (min)} \\
\cmidrule(lr){2-4} \cmidrule(lr){5-7}
 & Obj. $\downarrow$ & Gap $\downarrow$ & Fea. $\uparrow$ & Obj. $\downarrow$ & Gap $\downarrow$ & Fea. $\uparrow$ \\
\midrule
\multicolumn{7}{@{}l}{\textit{Reference solutions and solver heuristics}} \\[1pt]
\methodcite{Gurobi (100 s)}{gurobi2026} & 144.5 & 0.761 & 100 & 127.7 & 1.042 & 100 \\
\methodcite{SCIP (3,600 s)}{achterberg2009scip} & 143.4 & 0.00 & 100 & 126.4 & 0.00 & 100 \\
\methodcite{SCIP}{achterberg2009scip} & 2,242.9 & 93.60 & 100 & 2,404.8 & 94.75 & 100 \\
\methodcite{Gurobi}{gurobi2026} & 2,975.9 & 95.18 & 100 & 3,756.3 & 96.64 & 100 \\
\midrule
\multicolumn{7}{@{}l}{\textit{A. Complete assignments without MILP calls}} \\[1pt]
Greedy & 154.4 & 7.07 & 100 & 136.2 & 7.19 & 100 \\
\methodcite{Neural Diving}{nair2020solving} & 179.0 & 17.88 & 0.01 & \nogap & \nogap & 0.0 \\
\methodcite{IP Guided DDPM}{zeng2024effective} & 877.5 & $83.71\,\pm\,0.78$ & 39.7 & 2,586.0 & $93.63\,\pm\,4.36$ & 31.6 \\
\methodcite{IP Guided DDIM}{zeng2024effective} & 892.0 & $64.20\,\pm\,33.18$ & 96.9 & 1,147.8 & $72.61\,\pm\,25.52$ & 96.6 \\
\methodcite{CGD (relaxation)}{divito2026learning} & 172.6 & $24.45\,\pm\,6.00$ & 0.21 & 185.9 & $35.11\,\pm\,3.42$ & 0.66 \\
\oursrow \textbf{CGMD-IP} & 151.4 & $\boldsymbol{5.23\,\pm\,0.97}$ & 100 & 135.2 & $\boldsymbol{6.53\,\pm\,1.01}$ & 100 \\
\midrule
\multicolumn{7}{@{}l}{\textit{B. Final completion or repair}} \\[1pt]
\methodcite{SCIP (1 s)}{achterberg2009scip} & 165.3 & 13.21 & 100 & 201,779.4 & 99.94 & 100 \\
\methodcite{Neural Diving + CompleteSol}{nair2020solving} & 158.7 & $9.59\,\pm\,0.07$ & 100 & 143.9 & $12.20\,\pm\,0.33$ & 100 \\
\methodcite{Predict-and-Search}{han2023gnn} & 158.5 & $9.48\,\pm\,0.10$ & 100 & 141,265.0 & $99.91\,\pm\,0.00$ & 100 \\
\methodcite{ConPaS}{huang2024contrastive} & 158.8 & $9.67\,\pm\,0.01$ & 100 & 48,298.5 & $99.60\,\pm\,0.33$ & 100 \\
\methodcite{Apollo-MILP}{liu2025apollo} & 169.4 & $15.29\,\pm\,1.07$ & 100 & 96,241.5 & $99.87\,\pm\,0.00$ & 100 \\
\methodcite{IP Guided DDIM + CompleteSol}{zeng2024effective} & 275.5 & $38.37\,\pm\,28.02$ & 100 & 334.6 & $47.49\,\pm\,30.67$ & 100 \\
\methodcite{CGD (final repair)}{divito2026learning} & 418.2 & $65.17\,\pm\,5.32$ & 100 & 433.1 & $68.86\,\pm\,9.64$ & 100 \\
\oursrow \textbf{CGMD-IP + CompleteSol} & 153.4 & $\boldsymbol{6.47\,\pm\,0.32}$ & 100 & 139.1 & $\boldsymbol{9.14\,\pm\,0.22}$ & 100 \\
\bottomrule
\end{tabular}
\endgroup
\end{table}

\subsection{Runtime and fixed-budget optimization}\label{sec:runtime}
Sequential base-chain times on the four training-size test sets (\Cref{tab:timing}) range from $1.054$ to $3.146$\,s per sample, excluding root-LP features. These costs include substantial propagation and LP work, and the one-level control is faster. Appendix~\ref{app:statistics} reports the timing protocol and computational breakdown.

\paragraph{A 1,000\,s optimization budget.}\label{sec:timed-results}
We also evaluate generation quality under a 1,000\,s time limit per instance, following the setting of several previous works~\citep{han2023gnn,huang2024contrastive,liu2025apollo}. Among fully scored configurations in \Cref{app:timed}, CGMD-IP + TR has the lowest mean gap on SC(3000), IS, and CA, and the second-lowest on SC(4000), behind ConPaS.


\section{Conclusion}\label{sec:conclusion}
Masked partial assignments provide a practical interface between learned conditional predictions and residual constraint reasoning. CGMD-IP uses this interface to generate verified integer solutions through repeated prediction, propagation, and bounded recovery. The experiments support iterative generation, demonstrate transfer to larger set-cover instances, and show that both the controller and the available solver budget materially affect performance. The method is useful as a learned primal component, including within solver-assisted search.

\FloatBarrier
\label{maintext:end}
\clearpage
\bibliographystyle{abbrvnat}
\bibliography{ref}
\clearpage
\appendix
\onecolumn
\section{Supporting Properties}
\label{app:proofs}
\label{sec:main_res}

\begin{theorem}[Clean-value posterior]
\label{thm:app-posterior}
Let $X^0\sim\hat\pi_I$ and obtain $Z^k$ by independently masking each
coordinate with probability $1-\alpha_k$, independently of its value.
For a state $z$ with $\Pr(Z^k=z\mid I)>0$, let
$V=\{i:z_i\ne\mask\}$. Then, for every $i\notin V$ and
$v\in D_i$,
\begin{equation}
  \Pr(X_i^0=v\mid Z^k=z,I)
  =\Pr(X_i^0=v\mid X_V^0=z_V,I).
\end{equation}
In particular, the clean-value posterior has no additional dependence
on the masking level once the visible coordinates and values are given.
\end{theorem}

\begin{proof}
The masking likelihood is zero for clean vectors inconsistent with
$z_V$ and equals the same factor
$\alpha_k^{|V|}(1-\alpha_k)^{n-|V|}$ for every consistent vector.
This factor cancels in Bayes' rule, giving
\[
  \Pr(X^0=x\mid Z^k=z,I)
  =\frac{\hat\pi_I(x)\mathbf{1}\{x_V=z_V\}}
         {\sum_u\hat\pi_I(u)\mathbf{1}\{u_V=z_V\}}.
\]
Summing over $x$ with $x_i=v$ proves the identity. The
positive-probability assumption also covers the endpoint levels.
\end{proof}
The masking likelihood is constant over all pool members consistent with $z_V$, so it cancels in Bayes' rule. This explains why an explicit time embedding is unnecessary for the ideal clean-value predictor, a property already underlying time-independent masked-diffusion parameterizations \citep{sahoo2024simple,shi2024simplified}.
For the next result, write every constraint as $a_j^\top x\le b_j$, negating both sides of a $\ge$ constraint and splitting each equality into two inequalities.
Let $B_\sigma=[\ell,u]$ be the finite working box of the current
state, with integer endpoints, and let
$\mathcal F_\sigma=\mathcal F_I(Z)\cap B_\sigma$ be its feasible
integer completions. The domains are integer intervals, as in the
main formulation.

\begin{theorem}[Constraint-processing guarantees]
\label{thm:app-constraint-processing}
In exact arithmetic, the following statements hold.
\begin{enumerate}
\item Activity-based integer bound propagation preserves every point
of $\mathcal F_\sigma$. An empty domain or a row whose minimum activity
over the current box exceeds its right-hand side therefore certifies
$\mathcal F_\sigma=\varnothing$. An infeasible residual LP also rules out every feasible integer
completion, since each such completion satisfies the relaxation.

\item For $c_i\ne0$, let $t_i=\ell_i$ if $c_i>0$, and $t_i=u_i$
if $c_i<0$. Suppose
\begin{equation}
  \max_{x\in B_\sigma}a_j^\top x\le b_j
  \quad\text{for every }j\text{ with }a_{ji}c_i<0.
  \label{eq:dual-condition}
\end{equation}
Fixing $x_i=t_i$ preserves the minimum objective over
$\mathcal F_\sigma$ whenever this set is nonempty. The same holds
for any sequence of such fixings, each checked in its current box,
interleaved with sound propagation.
\end{enumerate}
\end{theorem}

\begin{proof}
For any feasible completion and any row,
\[
  a_{ji}x_i\le b_j-L_{j,-i},\qquad
  L_{j,-i}=\sum_{r\ne i}\min\{a_{jr}\ell_r,a_{jr}u_r\}.
\]
For $a_{ji}>0$ this gives the necessary upper bound
$x_i\le\lfloor(b_j-L_{j,-i})/a_{ji}\rfloor$. For $a_{ji}<0$, it
gives the necessary lower bound
$x_i\ge\lceil(b_j-L_{j,-i})/a_{ji}\rceil$. Zero coefficients give
no bound. Intersecting domains with these necessary bounds preserves
all feasible completions, and induction handles repeated propagation.
A domain or row contradiction rules out any such completion.
The LP claim follows because the residual relaxation contains
every feasible integer completion.

For the second claim, take $x\in\mathcal F_\sigma$ and replace $x_i$
by $t_i$ to obtain $x'$. The point remains in the working box and
integer domains. If $a_{ji}c_i\ge0$, the row activity cannot increase.
Every other row holds throughout the box by
\eqref{eq:dual-condition}, so $x'$ remains feasible. Moreover,
$c^\top x'-c^\top x=c_i(t_i-x_i)\le0$.
Thus every feasible completion has a completion of the reduced state
with no larger objective. Since the reduced feasible set is a subset
of the original one, their minimum objectives coincide. Applying the
argument successively, together with the first claim, proves the
statement for interleaved fixings and propagation.
\end{proof}

\paragraph{Termination and verification.}
Between remasking events, each committed block fixes at least one
previously masked variable, so at most $n$ blocks can be committed.
The finite limits on retries and remasking therefore ensure
termination, provided each subroutine terminates.
The algorithm returns only assignments accepted by the final verifier.
\FloatBarrier
\section{Details of integer programming datasets}\label{app:benchmarks}
We evaluate our methods on four IP datasets generated by the Ecole library~\citep{prouvost2020ecole}, following the four binary families evaluated by \citet{zeng2024effective}. Instances are drawn with the generators of Ecole 0.8.2 on SCIP 10.0.3, with one seeded random-number generator per instance. They follow the benchmark distributions, with draws independent of those of the benchmark papers. All objectives are stored in minimization form, and CA and IS objectives are displayed in their original maximization form.
\begin{table}[htbp]
\centering\small
\caption{Benchmark dimensions and training scope. Every variable is binary. Row counts are means over the 100 test instances when the graph structure varies.}
\label{tab:benchmarks}
\begin{tabular}{@{}lrrll@{}}
\toprule
Test set & Variables & Rows & Objective & Model \\
\midrule
SC(2000) & 2,000 & 1000 & Min. & Trained \\
SC(3000) & 3,000 & 1500 & Min. & Transfer \\
SC(4000) & 4,000 & 2000 & Min. & Transfer \\
CF & 5,050 & 5151 & Min. & Trained \\
CA & 1,500 & 779.8 & Max. & Trained \\
IS & 1,500 & 6,351.9 & Max. & Trained \\
\bottomrule
\end{tabular}
\end{table}

\subsection{Set cover}
For $m$ elements and $n$ candidate sets, $a_{ji}=1$ when set $i$ covers element $j$. We solve
\[
 \min_{x\in\{0,1\}^n}\sum_i c_ix_i
 \quad\text{subject to}\quad Ax\ge\boldsymbol1.
\]
SC(2000), SC(3000), and SC(4000) have $(m,n)=(1000,2000),(1500,3000),(2000,4000)$, respectively. Incidence density is $0.05$, with exactly $\lfloor0.05mn\rfloor$ nonzeros, at least one nonzero per row, and at least two per column. Costs are independently sampled integers from 1 through 100. The comparison heuristic selects sets by cost per newly covered element and then deletes redundant selected sets, most expensive first, following the greedy set-cover principle \citep{chvatal1979greedy}.

\subsection{Capacitated facility location}
There are 100 customers, indexed by $i$, and 50 facilities, indexed by $j$. Binary $x_{ij}$ assigns customer $i$ to facility $j$ and binary $y_j$ opens facility $j$. With demands $d_i$, capacities $s_j$, transport costs $t_{ij}$, and fixed costs $f_j$, the formulation is
\[
\begin{aligned}
 \min_{x,y}\quad &\sum_{ij}t_{ij}x_{ij}+\sum_jf_jy_j,\\
 \text{subject to}\quad &\sum_jx_{ij}\ge1 &&\forall i,\\
 &\sum_i d_i x_{ij}\le s_jy_j &&\forall j,\\
 &x_{ij}\le y_j &&\forall i,j,\\
 &\sum_j s_jy_j\ge\sum_i d_i,\qquad x_{ij},y_j\in\{0,1\}.
\end{aligned}
\]
This gives $5000+50=5050$ variables and $100+50+5000+1=5151$ rows. The covering inequalities allow multiple assignments in a feasible vector. They are not exactly-one constraints. Positive transport costs discourage redundant assignments at an optimum but do not remove them from the feasible set.

Customer and facility coordinates are uniform on the unit square. Demands are integers in $[5,35]$ and raw capacities in $[10,160]$. Capacities are rescaled to a target capacity-to-demand ratio of five and truncated to integers. Fixed costs use the generator's integer scale in $[100,110]$ times the square root of raw capacity, plus an integer constant in $[0,90]$, followed by truncation. Transport cost is ten times demand times Euclidean distance. The experimental formulation explicitly uses binary assignments, whereas Ecole's documented default permits continuous assignments.

\subsection{Combinatorial auctions}
CA uses 500 real items and 1500 bids. For bid price $p_b$ and item set $S_b$, including any bidder-specific dummy item, we maximize $\sum_b p_bx_b$ subject to $\sum_{b:i\in S_b}x_b\le1$ for each item. The generator follows the arbitrary-relationship CATS construction \citep{leytonbrown2000towards}, with common item values in $[1,100]$, private-value deviation $0.5$, add-item probability $0.65$, at most five sub-bids, additivity $0.2$, budget factor $1.5$, and resale factor $0.5$. Dummy items enforce exclusivity among alternative bids. The greedy comparator orders bids by price divided by the square root of bundle size \citep{lehmann2002truth}.

\subsection{Maximum independent set}
IS uses a 1,500-vertex preferential-attachment graph with affinity four \citep{barabasi1999emergence}. The generator's initial star and subsequent four-neighbor attachments yield 5,984 graph edges. We maximize $\sum_vx_v$ subject to $\sum_{v\in Q}x_v\le1$ for each clique in a greedy clique partition and each remaining uncovered edge. Redundant singleton rows are retained by this Ecole-style formulation. Clique constraints preserve the independent-set feasible set while strengthening its LP representation \citep{padberg1973facial}. Greedy repeatedly chooses a minimum-degree vertex and removes it and its neighbors.

\subsection{Splits, labels, and references}
Each base family has 800 training, 100 validation, and 100 test instances generated independently. Each of the two larger set-cover test sets---SC(3000) and SC(4000)---contains 100 fresh instances. The corresponding training-size models are used without retraining. All validation instances of each base family were used to select the training settings and network architecture. The sampler settings, dual fixing included, were fixed beforehand in an earlier implementation, where observations on different larger SC draws informed dual fixing. The larger-instance experiments are reported in \Cref{tab:transfer}.

Each training instance has a 1,000 s single-threaded SCIP run to collect feasible solutions. The first 500\,s use the true objective. Four searches with randomly perturbed objectives and two restarted true-objective searches share the remainder. Verified solutions are deduplicated and reduced by max--min Hamming diversity to at most 50. All four training families have 50 recorded solutions per pool. Every model trained here reads these same pools using its method-specific label selection. Published results of \citet{zeng2024effective} use their original pools of 500 stored solutions per instance.

The 3,600\,s SCIP run proves the reference optimal on 100, 59, 2, 98, 0, and 82 of the 100 test instances of SC(2000), SC(3000), SC(4000), CF, CA, and IS.

\FloatBarrier
\section{Details on network architecture and training}\label{app:implementation}

\subsection{Feature construction}
From the activity bounds \eqref{eq:activity}, the network receives normalized residual
slacks derived from $b_j-L_j$ and $U_j-b_j$, the contribution of fixed variables, and whether the row holds for every
point in the current box. After an independent-set vertex is fixed to one, for example, its packing rows immediately communicate that neighboring vertices cannot also be one. After a set-cover row is satisfied, its residual features indicate that further coverage is unnecessary.

Table~\ref{tab:features} lists the denoiser inputs. Dynamic row
features record fixed contributions, the activity-based slacks
$b_j-L_j$ and $U_j-b_j$, and whether the row holds throughout the current working box. Objective, bound, and coefficient features are normalized. Residual slacks are clipped to $[-10,10]$, and missing LP features have presence indicators.
\begin{table}[tbp]
\centering
\caption{Denoiser inputs. Counts include indicator features.}\label{tab:features}
\begin{tabularx}{\textwidth}{@{}lrX@{}}\toprule
Object & Count & Contents\\\midrule
Variable: static &9& Scaled cost, log degree, lower/upper bounds, two infinite-bound flags, integer indicator, token indicator, log domain size.\\
Variable: root LP &6& LP value, fractionality, reduced cost, lower/upper-bound activity, LP-present indicator.\\
Variable: dynamic &4& Mask indicator, visible value, admissible-domain fraction, sampled-decision indicator.\\
Row: static &5& Three row-sense indicators, normalized right-hand side, log degree.\\
Row: root LP &3& Dual value, slack, LP-present indicator.\\
Row: dynamic &7& Fixed contribution, two residual slacks, two infinite-activity flags, fixed-variable fraction, guaranteed-row indicator.\\
Edge &2& Coefficient normalized by its row scale and column scale.\\
Candidate value &5& Value, lower/upper-bound indicators, normalized objective contribution, position in domain.\\\bottomrule
\end{tabularx}
\end{table}
For a binary variable, the candidate feature vectors are $[0,1,0,0,0]$ and $[1,0,1,c_i/\max_r|c_r|,1]$, with a safe scale convention when all objective coefficients vanish. The head scores candidates rather than treating an integer value as a continuous regression target. The present experiments do not test how this scales to large domains.

\subsection{Graph denoiser architecture}
\label{sec:cgmd-gnn-architecture}

Let $\xi_i(\sigma,I)\in\mathbb{R}^{19}$ and
$\zeta_j(\sigma,I)\in\mathbb{R}^{15}$ be the variable and row features
of the current controller state, and let $\epsilon_{ij}\in\mathbb{R}^{2}$
be the input edge features. The two edge channels are the coefficient
normalized by its row and column scales, respectively. We write
$[\cdot,\cdot]$ for concatenation and $d=136$ for the embedding width. An
MLP with widths $d_0\to d_1\to\cdots\to d_r$ consists of biased linear
layers with ReLU between consecutive layers and no activation after its
final linear layer.

\paragraph{Input encoders.}
Separate MLPs $E_{\rm v}:19\to136\to136$, $E_{\rm c}:15\to136\to136$,
and $E_{\rm e}:2\to136\to136$, each followed by its own LayerNorm
\citep{ba2016layer}, initialize the variable, row, and edge states:
\[
  h_i=\operatorname{LN}_{\rm v}\!\left(E_{\rm v}(\xi_i)\right),
  \qquad
  g_j=\operatorname{LN}_{\rm c}\!\left(E_{\rm c}(\zeta_j)\right),
  \qquad
  e_{ij}=\operatorname{LN}_{\rm e}\!\left(E_{\rm e}(\epsilon_{ij})\right).
\]

\paragraph{Gated half-convolutions.}
A half-convolution passes messages from source to destination nodes
(variables to rows, or rows to variables). Write $\eta$ for the current
embeddings and $N(w)$ for the sources incident to destination $w$. For
each nonzero $(u,w)$,
\[
  \gamma_{uw}=W_{\rm g}[\eta_u,\eta_w,e_{uw}]+b_{\rm g},
  \qquad
  m_{uw}=\operatorname{sigmoid}(\gamma_{uw})\odot\left(W_{\rm m}\eta_u+b_{\rm m}\right),
\]
with $W_{\rm g}\in\mathbb{R}^{d\times3d}$ and $W_{\rm m}\in\mathbb{R}^{d\times d}$,
so the gate scales the message channel by channel. With
$S_w=\sum_{u\in N(w)}m_{uw}$ and $M_w=S_w/\max\{|N(w)|,1\}$, the
destination is updated by
\[
  \eta_w\leftarrow \eta_w+\operatorname{ReLU}\!\left(\operatorname{LN}\!\left(
  W_{\rm u}\eta_w+b_{\rm u}+\omega\odot M_w+\varsigma\odot S_w\right)\right),
\]
with learned per-channel weights $\omega$, initialized to one, and
$\varsigma$, initialized to zero. Each half-convolution therefore starts
as a gated mean aggregator and learns how much of the sum to add. An
empty-neighborhood aggregate is zero.

\paragraph{Twelve rounds with four weight sets.}
Each round first updates rows from variables and then variables from
the updated rows. Except in the last round, every edge state is then
updated from the gate pre-activation of the second half-convolution,
$e_{ij}\leftarrow e_{ij}+\operatorname{ReLU}(\operatorname{LN}(\gamma_{ij}))$,
the edge rule of residual gated graph convolutional networks
\citep{bresson2017residual}. The network runs 12 rounds, and round $r$
uses weight set $r \bmod 4$: each of the four weight sets, holding two
half-convolutions and an edge LayerNorm, is applied three times. After
the last round, the variable embeddings pass through a final LayerNorm,
giving $h_i^{\rm out}$.

\paragraph{Candidate scoring.}
For each variable $i$ and candidate value $v\in D_i$, let
$\kappa_{i,v}\in\mathbb{R}^{5}$ be the candidate feature vector described
above. A candidate encoder $\phi:5\to128\to128$ and a scalar scoring
head $f:264\to128\to128\to 1$ give
\[
  s_i(v)=f\!\left([h_i^{\rm out},\phi(\kappa_{i,v})]\right),
  \qquad
  p_{\theta,i}(v\mid\sigma,I)
    =\frac{\exp(s_i(v))}
           {\sum_{v'\in D_i}\exp(s_i(v'))}.
\]
The same $\phi$ and $f$ are used for all variables and candidates. In the reported binary
experiments, the sampler passes no admissibility mask to the network.
A singleton admissible domain is fixed by the controller, so every
variable still masked has both binary values available. Only the
predictions for masked variables are used.

\begin{figure*}[t]
  \centering
  \includegraphics[width=\textwidth]{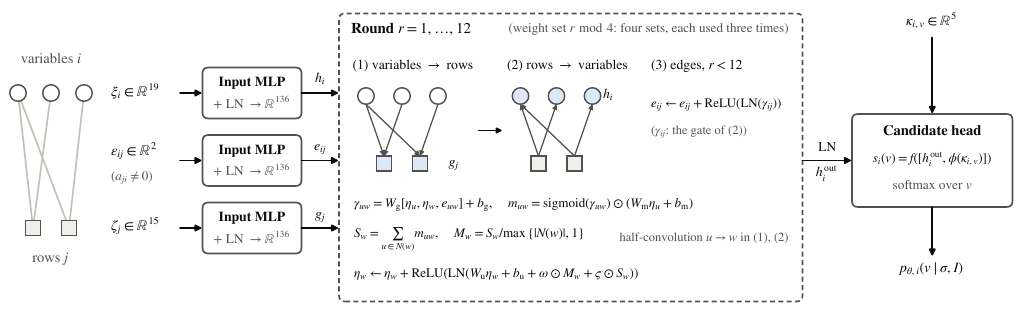}
  \caption{Graph denoiser. Variable, constraint, and edge features
are embedded and updated by 12 rounds of gated message passing,
using four shared weight sets. Each round updates constraints
and then variables. A shared head scores candidate values from the final
variable embeddings.}
  \label{fig:cgmd-gnn-architecture}
\end{figure*}

\paragraph{Model configuration.}
The denoiser has 878,673 parameters. All linear layers include
biases, LayerNorm uses learned scale and bias, and no dropout is
applied. The same architecture is used for all four problem
families. Shared maps with sum and mean aggregation make the network
equivariant to consistent permutations of variable nodes, row nodes,
nonzeros, and their feature tensors.
Figure~\ref{fig:cgmd-gnn-architecture} summarizes the architecture.

\subsection{Pool weighting and training details}\label{app:training}\label{sec:training}
Each training instance has a pool $\mathcal S_I$ of up to 50 verified SCIP solutions collected within 1,000\,s of single-thread SCIP.
Define $F_I^{\min}=\min_{z\in\mathcal S_I}F_I(z)$ and
\begin{align}
s_I
&=\max\left\{
1,\median_{z\in\mathcal S_I}|F_I(z)-F_I^{\min}|
\right\},\nonumber\\
\hat\pi_I(z)
&=
\frac{\exp[-\beta(F_I(z)-F_I^{\min})/s_I]}
{\sum_{u\in\mathcal S_I}
 \exp[-\beta(F_I(u)-F_I^{\min})/s_I]},
\qquad \beta=20.
\label{eq:pool}
\end{align}
The weighting strongly favors near-best
pool members: the mean effective label counts, $1/\sum_z\hat\pi_I(z)^2$,
are 1.16, 1.17, 1.29, and 1.00 for SC, CF, CA, and IS, respectively. Thus, most training weight is concentrated on one or a few solutions in each pool.

\paragraph{Training objective.}
For each graph $I_b$ in a minibatch, we draw one joint target
$x_b^0\sim\hat\pi_{I_b}$, choose a masking level $k_b\in\{1,\ldots,K\}$,
and mask coordinates independently using \eqref{eq:mask}. Each graph's level
has a uniform marginal distribution. The minibatch stratification is described
below. We minimize
\begin{equation}\label{eq:loss}
 \widehat{\mathcal L}(\theta)
 =\frac1B\sum_{b=1}^B\frac{K}{k_b n_b}
 \sum_{i\in M(Z_b)}-\log p_{\theta,i}(x^0_{b,i}\mid\sigma_b,I_b).
\end{equation}
Here $B$ is the batch size, $n_b$ is the number of variables in $I_b$, and
$\sigma_b$ is the training state constructed from the masked assignment $Z_b$
and instance $I_b$. All masked targets come from the same sampled pool member.
Training masks are not propagated, so inference can visit residual
states outside the training masking distribution.
The factor $1/k_b$ is the discrete reverse reveal weight
\citep{sahoo2024simple,shi2024simplified}. Since
$\E[|M(Z_b)|\mid k_b,I_b]=n_bk_b/K$, the normalization gives each level
the same expected total token weight, without dividing by the realized
mask count.

\paragraph{Optimization protocol.}
Each epoch visits every training instance once, in a fresh random order,
in batches of $B=2$ graphs. To stratify corruption levels, sample $u$ uniformly
from $(0,1)$, form the $B$ levels $\lceil K(b+u)/B\rceil$ for
$b=0,\ldots,B-1$, and randomly assign them to the $B$ batch positions.
Each graph position then has the required marginal uniform level distribution.

Optimization uses AdamW \citep{loshchilov2019decoupled} for 100 epochs, peak learning rate $2\times10^{-4}$ after a 1,000-step linear
warm-up, cosine decay to $3\times10^{-5}$, weight decay $0.01$ on weight
matrices only, and gradient-norm clipping at one. Each family has separate
models for seeds 0, 1, and 2, and every run uses the exponential moving
average of its weights at the final step. The batch size, learning-rate
schedule, checkpoint type, and network were selected on validation
instances. The number of levels $K=64$, confidence order, temperature $0.5$, and the controller
configuration were carried over from earlier models without retuning.
\FloatBarrier
\section{Comparison with published results}\label{app:baselines}
\begin{table}[!tbp]
\centering
\caption{Published-number counterpart of Table~\ref{tab:complete}, with the same dataset columns and solver-use groups. Baseline values are from \citet[Table~1]{zeng2024effective}.}
\label{tab:published-complete}
\begingroup
\fontsize{8.2}{9.7}\selectfont
\setlength{\tabcolsep}{1.4pt}
\renewcommand{\arraystretch}{1.08}
\renewcommand{\methodcite}[2]{\parbox[c]{\linewidth}{\raggedright #1\par\vspace{-1pt}\fontsize{7.0}{7.8}\selectfont\citep{#2}}}
\resizebox{\textwidth}{!}{%
\begin{tabular}{@{}>{\raggedright\arraybackslash}m{80pt}rrrrrrrrrrrr@{}}
\toprule
\textbf{Method} & \multicolumn{3}{c}{\textbf{SC(2000)} (min)} & \multicolumn{3}{c}{\textbf{CF} (min)} & \multicolumn{3}{c}{\textbf{CA} (max)} & \multicolumn{3}{c}{\textbf{IS} (max)} \\
\cmidrule(lr){2-4} \cmidrule(lr){5-7} \cmidrule(lr){8-10} \cmidrule(lr){11-13}
 & Obj. $\downarrow$ & Gap $\downarrow$ & Fea. $\uparrow$ & Obj. $\downarrow$ & Gap $\downarrow$ & Fea. $\uparrow$ & Obj. $\uparrow$ & Gap $\downarrow$ & Fea. $\uparrow$ & Obj. $\uparrow$ & Gap $\downarrow$ & Fea. $\uparrow$ \\
\midrule
\multicolumn{13}{@{}l}{\textit{Reference solutions and solver heuristics}} \\[1pt]
\methodcite{Gurobi (100 s)}{gurobi2026} & 168.3 & 0.0 & 100 & 11,405.5 & 0.0 & 100 & 36,102.6 & 0.0 & 100 & 685.3 & 0.0 & 100 \\
\methodcite{SCIP}{achterberg2009scip} & 1,967.0 & 91.4 & 100 & 84,748.4 & 86.5 & 100 & 28,007.4 & 22.4 & 100 & 447.8 & 34.7 & 100 \\
\methodcite{Gurobi}{gurobi2026} & 522.4 & 67.8 & 100 & 50,397.3 & 77.4 & 100 & 30,052.0 & 16.8 & 100 & 415.5 & 39.4 & 100 \\
\midrule
\multicolumn{13}{@{}l}{\textit{A. Complete assignments without MILP calls}} \\[1pt]
\methodcite{Neural Diving}{nair2020solving} & \nogap & \nogap & 0.0 & \nogap & \nogap & 0.0 & \nogap & \nogap & 0.0 & \nogap & \nogap & 0.0 \\
\methodcite{IP Guided DDPM}{zeng2024effective} & 577.9 & 70.8 & 95.7 & 58,488.1 & 80.5 & 44.0 & 800.3 & 97.8 & 87.3 & 129.9 & 81.0 & 100 \\
\methodcite{IP Guided DDIM}{zeng2024effective} & 533.5 & 68.5 & 99.8 & 25,119.2 & 54.6 & 89.7 & 26,916.9 & 25.4 & 97.1 & 455.6 & 33.5 & 99.7 \\
\oursrow \textbf{CGMD-IP (ours)} & 174.8 & 3.45 & 100 & 12,343.4 & 7.54 & 90.4 & 35,828.4 & 1.69 & 100 & 684.6 & 0.220 & 100 \\
\midrule
\multicolumn{13}{@{}l}{\textit{B. Final completion or repair}} \\[1pt]
\methodcite{Neural Diving + CompleteSol}{nair2020solving} & 849.0 & 80.2 & 100 & 14,259.8 & 20.0 & 81.3 & 30,143.6 & 16.5 & 87.0 & 484.1 & 29.4 & 90.4 \\
\methodcite{Predict-and-Search}{han2023gnn} & 593.7 & 71.7 & 100 & 32,119.8 & 64.5 & 100 & 31,159.5 & 13.7 & 100 & 587.9 & 14.2 & 100 \\
\methodcite{IP Guided DDIM + CompleteSol}{zeng2024effective} & 255.5 & 34.1 & 100 & 14,224.1 & 19.8 & 100 & 32,491.1 & 10.0 & 99.7 & 639.4 & 6.7 & 100 \\
\oursrow \textbf{CGMD-IP + CS (1 s)} & 174.4 & 3.22 & 100 & 12,321.6 & 7.36\textsuperscript{a} & 100 & 35,419.9 & 2.81 & 100 & 685.7 & 0.057 & 100 \\
\bottomrule
\end{tabular}
}
\endgroup
\par\vspace{3pt}
\begin{minipage}{\textwidth}\footnotesize \textsuperscript{a}CompleteSol retains 20\% of the proposal here, as in Table~\ref{tab:complete}. The published CF row of \citet{zeng2024effective} retains 10\%, at which our value is 10.92 (Table~\ref{tab:cf-coverage}).\end{minipage}
\end{table}

\begin{table}[!tbp]
\centering
\caption{Published-number counterpart of Table~\ref{tab:transfer}, with the same dataset columns and solver-use groups. Baseline values are from \citet[Table~3]{zeng2024effective}.}
\label{tab:published-transfer}
\begingroup
\fontsize{8.8}{10.3}\selectfont
\setlength{\tabcolsep}{2.1pt}
\renewcommand{\arraystretch}{1.08}
\begin{tabular}{@{}lrrrrrr@{}}
\toprule
\textbf{Method} & \multicolumn{3}{c}{\textbf{SC(3000)} (min)} & \multicolumn{3}{c}{\textbf{SC(4000)} (min)} \\
\cmidrule(lr){2-4} \cmidrule(lr){5-7}
 & Obj. $\downarrow$ & Gap $\downarrow$ & Fea. $\uparrow$ & Obj. $\downarrow$ & Gap $\downarrow$ & Fea. $\uparrow$ \\
\midrule
\multicolumn{7}{@{}l}{\textit{Reference solutions and solver heuristics}} \\[1pt]
\methodcite{Gurobi (100 s)}{gurobi2026} & 140.4 & 0.0 & 100 & 126.9 & 0.0 & 100 \\
\methodcite{SCIP}{achterberg2009scip} & 2,236.2 & 93.7 & 100 & 2,386.0 & 94.7 & 100 \\
\methodcite{Gurobi}{gurobi2026} & 718.8 & 80.5 & 100 & 1,454.5 & 91.3 & 100 \\
\midrule
\multicolumn{7}{@{}l}{\textit{A. Complete assignments without MILP calls}} \\[1pt]
\methodcite{Neural Diving}{nair2020solving} & \nogap & \nogap & 0.0 & \nogap & \nogap & 0.0 \\
\methodcite{IP Guided DDPM}{zeng2024effective} & 451.8 & 68.9 & 83.7 & 440.7 & 71.2 & 77.9 \\
\methodcite{IP Guided DDIM}{zeng2024effective} & 486.8 & 71.2 & 99.9 & 464.9 & 72.7 & 100 \\
\oursrow \textbf{CGMD-IP (ours)} & 151.4 & 5.23 & 100 & 135.2 & 6.53 & 100 \\
\midrule
\multicolumn{7}{@{}l}{\textit{B. Final completion or repair}} \\[1pt]
\methodcite{Neural Diving + CompleteSol}{nair2020solving} & 1,145.8 & 87.7 & 100 & 1,465.6 & 91.3 & 100 \\
\methodcite{Predict-and-Search}{han2023gnn} & 737.0 & 80.9 & 100 & 994.9 & 87.2 & 100 \\
\methodcite{IP Guided DDIM + CompleteSol}{zeng2024effective} & 217.4 & 35.4 & 100 & 195.9 & 35.2 & 100 \\
\oursrow \textbf{CGMD-IP + CS (1 s)} & 153.4 & 6.47 & 100 & 139.1 & 9.14 & 100 \\
\bottomrule
\end{tabular}
\endgroup
\end{table}

For transparency, the audit below contrasts our guided-diffusion reruns with published values from \citet{zeng2024effective}. Published values use different instance draws, though by the exact same generation mechanism. Some published results are better than our reruns. For completeness, we also add the CF results at a CompleteSol coverage of 10\%, the value \citet{zeng2024effective} state for CF, beside our 20\% results and their published CF values in \Cref{tab:cf-coverage}.

\begin{table}[!tbp]
\centering
\caption{CF completion and repair rows at CompleteSol coverages of 10\% and 20\%, beside the published CF values of \citet[Table~1]{zeng2024effective}, whose CompleteSol rows retain 10\%. Table~\ref{tab:complete} uses 20\% for uniformity.}
\label{tab:cf-coverage}
\begingroup
\fontsize{8.2}{9.7}\selectfont
\setlength{\tabcolsep}{1.4pt}
\renewcommand{\arraystretch}{1.08}
\renewcommand{\methodcite}[2]{\parbox[c]{\linewidth}{\raggedright #1\par\vspace{-1pt}\fontsize{7.0}{7.8}\selectfont\citep{#2}}}
\resizebox{\textwidth}{!}{%
\begin{tabular}{@{}>{\raggedright\arraybackslash}m{80pt}rrrrrrrrr@{}}
\toprule
\textbf{Method} & \multicolumn{3}{c}{\textbf{Ours, 10\% retained}} & \multicolumn{3}{c}{\textbf{Ours, 20\% retained}} & \multicolumn{3}{c}{\textbf{Published}} \\
\cmidrule(lr){2-4} \cmidrule(lr){5-7} \cmidrule(lr){8-10}
 & Obj. $\downarrow$ & Gap $\downarrow$ & Fea. $\uparrow$ & Obj. $\downarrow$ & Gap $\downarrow$ & Fea. $\uparrow$ & Obj. $\downarrow$ & Gap $\downarrow$ & Fea. $\uparrow$ \\
\midrule
\methodcite{SCIP (1 s)}{achterberg2009scip} & 14,521.5 & 21.40 & 100 & 14,533.3 & 21.46 & 100 & \nogap & \nogap & \nogap \\
\methodcite{Neural Diving + CompleteSol}{nair2020solving} & 13,691.2 & $16.63\,\pm\,0.21$ & 100 & 14,342.3 & $20.42\,\pm\,0.12$ & 100 & 14,259.8 & 20.0 & 81.3 \\
\methodcite{Predict-and-Search}{han2023gnn} & 14,484.1 & $21.20\,\pm\,0.09$ & 100 & 14,495.4 & $21.26\,\pm\,0.00$ & 100 & 32,119.8 & 64.5 & 100 \\
\methodcite{IP Guided DDIM + CompleteSol}{zeng2024effective} & 14,889.1 & $23.19\,\pm\,4.09$ & 100 & 14,860.8 & $23.18\,\pm\,1.50$ & 100 & 14,224.1 & 19.8 & 100 \\
\oursrow \textbf{CGMD-IP + CompleteSol} & 12,813.3 & $10.92\,\pm\,0.42$ & 100 & 12,321.6 & $7.36\,\pm\,1.00$ & 100 & \nogap & \nogap & \nogap \\
\bottomrule
\end{tabular}
}
\endgroup
\end{table}

\FloatBarrier
\section{Statistical Analysis and Runtime Details}\label{app:statistics}
\subsection{Ablation study}\label{app:ablation}
Table~\ref{tab:ablations} compares the full chain with controls that isolate the network, iteration, and controller. Without constraint feedback, the denoiser sampled in one pass produces almost no feasible output: $0.13\%$ of samples on SC(2000) and none on CF, CA, and IS. Replacing the network by a residual-LP prior gives feasible solutions but has a larger gap on every test set.

\begin{table}[tbp]
\centering\footnotesize
\caption{Controller and iteration ablations: complete-sample gap (\%). The network-free controller has one run. Learned variants have three training seeds.}
\label{tab:ablations}
\begin{tabular}{@{}lrrrrr@{}}
\toprule
Test set & No network & One step, $T=.5$ & One step, $T=.1$ & No dual fixing & Full chain \\
\midrule
SC(2000) & $16.13$ & $6.22\,\pm\,0.34$ & $3.82\,\pm\,0.20$ & $4.45\,\pm\,0.75$ & $3.45\,\pm\,0.65$ \\
SC(3000) & $19.19$ & $8.40\,\pm\,0.18$ & $5.61\,\pm\,0.25$ & $6.43\,\pm\,1.50$ & $5.23\,\pm\,0.97$ \\
SC(4000) & $18.94$ & $9.42\,\pm\,0.78$ & $6.20\,\pm\,0.71$ & $8.14\,\pm\,2.15$ & $6.53\,\pm\,1.01$ \\
CF & $11.78$ & $21.30\,\pm\,0.68$ & $14.61\,\pm\,1.11$ & $7.63\,\pm\,2.07$ & $7.54\,\pm\,2.16$ \\
CA & $19.56$ & $22.70\,\pm\,0.61$ & $20.29\,\pm\,0.79$ & $1.77\,\pm\,0.36$ & $1.69\,\pm\,0.33$ \\
IS & $6.305$ & $1.441\,\pm\,0.045$ & $0.472\,\pm\,0.034$ & $1.546\,\pm\,0.302$ & $0.220\,\pm\,0.063$ \\
\bottomrule
\end{tabular}
\begin{minipage}{\textwidth}\vspace{3pt}\footnotesize All entries have 100\% feasibility except CF: 100\%, 99.4\%, 98.4\%, 92.3\%, and 90.4\%, respectively. A one-step control uses one nominal reveal level. Recovery can require additional network calls.\end{minipage}
\end{table}

At temperature $T=0.5$, the 64-level chain improves over one-level generation on all six sets under the pooled two-standard-error rule. A colder one-level control ($T=0.1$) narrows the difference. The full chain remains better on CF, CA, and IS. On SC(2000), SC(3000), and SC(4000) the differences (full chain minus control) are $-0.37$, $-0.38$, and $+0.33$ percentage points, with standard errors $0.46$, $0.61$, and $0.74$, and on SC(4000) the control has the lower mean. Removing dual fixing raises the mean gap on all six sets, but the difference is established only on IS ($1.546\%$ versus $0.220\%$). The other differences are $-1.00$, $-1.20$, and $-1.61$ points on the three set-cover sets (standard errors $0.61$, $1.06$, and $1.38$), $-0.08$ ($1.76$) on CF, and $-0.08$ ($0.29$) on CA. In each case, gaps are computed only for feasible outputs and therefore do not account for failed samples.

Removing residual-LP rejection and recovery reduces CF feasibility to $53.3\%$, with a conditional gap of $8.01\pm3.03\%$. On SC(2000), CA, and IS this check and recovery never changed a sample. On SC(2000), random order with binomial reveal counts, in place of confidence order and the quota~\eqref{eq:block-count}, gives $2.10\pm0.18\%$ versus $3.45\pm0.65\%$ for the adopted setting.

\subsection{Hardware}
Networks are trained on single NVIDIA H100 (80\,GB) or H200 NVL GPUs. All test-time GPU computation, including the timing measurements and the 1,000\,s study, uses NVIDIA H200 NVL GPUs on hosts with two 32-core AMD EPYC 9335 CPUs, where every SCIP run in the tables, including the 3,600\,s references, uses one thread. Gurobi 13.0.3 runs with one thread on an Intel Xeon Gold 6126 host.

\subsection{Timing and mechanism attribution}

\begin{table}[!tbp]
\centering
\caption{Sampling time (seconds per output). Root-LP features and per-instance setup are excluded.}
\label{tab:timing}
\begingroup
\fontsize{8.8}{10.3}\selectfont
\setlength{\tabcolsep}{2.0pt}
\renewcommand{\arraystretch}{1.08}
\begin{tabular*}{\textwidth}{@{\extracolsep{\fill}}lrrrrrrr@{}}
\toprule
Test set & CGMD-IP & One step & No dual fixing & \methodcite{CGD}{divito2026learning} & \methodcite{DDIM}{zeng2024effective} \\
SC(2000) & 3.146 & 1.177 & 2.493 & 4.306 & 0.591 \\
CF & 2.986 & 1.310 & 2.481 & 3.538 & 2.092 \\
CA & 1.389 & 0.280 & 1.309 & 1.549 & 0.490 \\
IS & 1.054 & 0.281 & 0.960 & 3.687 & 0.496 \\
\bottomrule
\end{tabular*}
\endgroup
\end{table}

Timing measurements use training seed 0 on the first 20 test instances, with samples run sequentially. They exclude root-LP and feature preprocessing. The network normally runs about 62--64 times per chain, but CF averages roughly 79 calls because of recovery.

Propagation and dual fixing account for 39\% of chain time on SC, 51\% on CF, and 27\% on IS, and residual LPs account for approximately 45\% on CA. Dual fixing sets approximately 68\% of the selected IS vertices. On SC, dual fixing mainly removes unassigned sets whose elements are already covered.
\FloatBarrier
\section{The 1,000-Second Optimization Study}\label{app:timed}
We follow the evaluation setting of Predict-and-Search \citep{han2023gnn}, which ConPaS \citep{huang2024contrastive} and Apollo-MILP \citep{liu2025apollo} also use: each method runs once on each test instance with a time limit of 1,000\,s, and we record the best objective value it finds within the limit. The study uses SC(3000), SC(4000), CA, and IS because SCIP proves fewer than half of their instances optimal within 600\,s. There are 100 test instances per set and a single training seed (0), inference seed (0), and SCIP seed (0). This experiment measures per-instance optimization, not 30-sample generation.

\subsection{Trust-region variants}
CGMD-IP + TR first generates a verified chain sample $\hat x$, allowing at most half of the wall-clock budget for this phase. It then adds the trust region of Predict-and-Search around $\hat x$ and calls SCIP with the remaining time. Let $p_i$ be the denoiser's probability of $x_i=1$ at the fully masked state. The region takes the set $I_0$ of the $k_0$ variables with $\hat x_i=0$ and the smallest $p_i$ and the set $I_1$ of the $k_1$ variables with $\hat x_i=1$ and the largest $p_i$, and adds the constraint
\[
 \sum_{i\in I_0}x_i+\sum_{i\in I_1}(1-x_i)\le\Delta,
\]
so at most $\Delta$ of the selected variables can differ from $\hat x$. Predict-and-Search takes $I_0$ and $I_1$ from the probabilities of its own network over all variables, with value 0 on $I_0$ and 1 on $I_1$ in place of $\hat x$. On set cover, $(k_0,k_1)=(0.5n,0.01n)$ and $\Delta=0$, which fixes the selected variables, and Predict-and-Search uses $(0.8n,0)$ and $\Delta=0$. On CA, $(k_0,k_1)=(1200,15)$ and $\Delta=12$, or $(400,0)$ and $\Delta=10$ for Predict-and-Search. On IS, both use $(300,300)$ and $\Delta=15$. If a restricted subproblem is solved or declared infeasible early, the remaining budget can be used on the unrestricted problem.

\begin{table}[!tbp]
\centering
\caption{Fixed-budget optimization at 1,000\,s. Gap is the signed per-instance reference gap $(o_i-r_i)/|r_i|$ (\%) in minimization form, with $o_i$ the best verified objective found within 1,000\,s and $r_i$ the reference objective of the main tables, mean $\pm$ standard deviation over scored instances. Fea. is the percentage of the 100 attempted instances with a verified, scored solution.}
\label{tab:timed}
\begingroup
\fontsize{8.6}{10.1}\selectfont
\setlength{\tabcolsep}{1.8pt}
\renewcommand{\arraystretch}{1.08}
\resizebox{\textwidth}{!}{%
\begin{tabular}{@{}lrrrrrrrr@{}}
\toprule
\textbf{Method} & \multicolumn{2}{c}{\textbf{SC(3000)}} & \multicolumn{2}{c}{\textbf{SC(4000)}} & \multicolumn{2}{c}{\textbf{CA}} & \multicolumn{2}{c}{\textbf{IS}} \\
\cmidrule(lr){2-3}\cmidrule(lr){4-5}\cmidrule(lr){6-7}\cmidrule(lr){8-9}
 & Gap $\downarrow$ & Fea. $\uparrow$ & Gap $\downarrow$ & Fea. $\uparrow$ & Gap $\downarrow$ & Fea. $\uparrow$ & Gap $\downarrow$ & Fea. $\uparrow$ \\
\midrule
\multicolumn{9}{@{}l}{\textit{Conventional solvers}} \\[1pt]
\methodcite{Gurobi}{gurobi2026} & $0.2252\,\pm\,0.4928$ & 100 & $0.3334\,\pm\,0.6037$ & 100 & $0.4450\,\pm\,0.2934$ & 100 & $\boldsymbol{0.0000\,\pm\,0.0000}$ & 100 \\
\methodcite{SCIP}{achterberg2009scip} & $0.0196\,\pm\,0.1772$ & 100 & $0.1159\,\pm\,0.3179$ & 100 & $0.1762\,\pm\,0.2061$ & 100 & $0.0281\,\pm\,0.0751$ & 100 \\
\midrule
\multicolumn{9}{@{}l}{\textit{Solver-assisted methods}} \\[1pt]
\methodcite{Neural Diving}{nair2020solving} & $0.0255\,\pm\,0.1806$ & 100 & $0.2565\,\pm\,0.5686$ & 100 & $0.1510\,\pm\,0.2070$ & 100 & $\boldsymbol{0.0000\,\pm\,0.0000}$ & 100 \\
\methodcite{Predict-and-Search}{han2023gnn} & $0.0196\,\pm\,0.1124$ & 100 & $0.1147\,\pm\,0.4679$ & 100 & $0.2093\,\pm\,0.2392$ & 100 & $0.0015\,\pm\,0.0146$ & 100 \\
\methodcite{ConPaS}{huang2024contrastive} & $0.0127\,\pm\,0.1314$ & 100 & $\boldsymbol{0.0600\,\pm\,0.3751}$ & 100 & $0.2039\,\pm\,0.2195$ & 100 & $0.0030\,\pm\,0.0208$ & 100 \\
\methodcite{Apollo-MILP}{liu2025apollo} & $0.0519\,\pm\,0.2328$ & 100 & $0.0917\,\pm\,0.3092$ & 100 & $0.4132\,\pm\,0.2566$ & 100 & $0.0015\,\pm\,0.0146$ & 100 \\
\methodcite{CGD MILP}{divito2026learning} & $179.0613\,\pm\,69.9335$ & 100 & $266.3414\,\pm\,92.2272$ & 100 & $62.4960\,\pm\,3.9142$ & 100 & $5.3919\,\pm\,0.7752$ & 100 \\
\oursrow \textbf{CGMD-IP + TR} & $\boldsymbol{0.0125\,\pm\,0.0883}$ & 100 & $0.0830\,\pm\,0.3794$ & 100 & $\boldsymbol{0.1466\,\pm\,0.1761}$ & 100 & $\boldsymbol{0.0000\,\pm\,0.0000}$ & 100 \\
\bottomrule
\end{tabular}
}
\endgroup
\par\vspace{3pt}
\begin{minipage}{\textwidth}\footnotesize Learned methods use training seed 0, and each method runs once per instance. TR denotes trust region. Bold identifies the lowest observed mean among fully scored (100/100) configurations.\end{minipage}
\end{table}

\end{document}